\documentclass[11pt]{article}
\usepackage{amssymb}
\usepackage{enumerate}
\usepackage{enumitem}
\usepackage{mathrsfs}
\usepackage{latexsym,amsmath,amssymb,amsfonts,epsfig,graphicx,cite,psfrag}
\usepackage{eepic,color,colordvi,amscd}
\usepackage{verbatim}
\usepackage{appendix}

\usepackage{float}
\usepackage{graphicx}
\usepackage{cite}
\usepackage{caption}
\usepackage{subcaption}

\newcommand{\qed}{\hfill $\Box $}
\newcommand{\pf}{\noindent {\bf Proof.} }
\newtheorem{theorem}{Theorem}
\newtheorem{lemma}[theorem]{Lemma}

\newcommand{\ex}{{\rm ex}}
\newcommand{\G}{{\cal G}}

\begin{document}	
	\title{Anti-Ramsey number for independent cliques\thanks{Supported by National Key Research and Development Program of China 2023YFA1010203 and the National Natural
Science Foundation of China under grant No.12271425}}
\author{Hongliang Lu,\ Xinyue Luo and Xinxin Ma\\School of Mathematics and Statistics\\
Xi'an Jiaotong University\\
Xi'an, Shaanxi 710049, China\\
\smallskip\\
}
	\date{}	
	\maketitle
	
	\begin{abstract}
		An edge-colored graph is called a \textit{rainbow graph} if all the colors on its edges are distinct. Given a positive integer $n$ and a graph $G$, the \textit{anti-Ramsey number} $ar(n,G)$ is defined to be 
the minimum integer \(r\) such that every edge-coloring of \(K_n\) using exactly \(r\) colors contains a rainbow copy of \(G\).
	In this paper, we determine the anti-Ramsey number $ar(n, tK_k)$ for  $n\geq 2k^6+2k^3(t-2)^2+2(t-2)^2 $ where $ k\geq 4 $ and $ t\geq 2 $.
		
	\end{abstract}
	\begin{flushleft}
	\end{flushleft}
	\section{Introduction}
	We consider finite graphs without multiple edges or loops. Let  $G$ be a graph with vertex set $V (G)$ and edge set $E(G)$.  The number of edges in $ G $ is denoted by $ e(G) $, i.e., $e(G):=|E(G)|$. The number of vertices of $ G $ is denoted by $|G|$.
	For a subset $X\subseteq V (G)$, $G-X$  denotes the graph obtained by deleting all vertices of $X$ and all edges incident with them
	from the graph $G$. When $X=\{x\}$, we use $G-x$ instead of $G-\{x\}$. If $Y\subseteq E(G)$, then $G-Y$ denotes the graph obtained by deleting all edges of $Y$ from $G$. 
	A subgraph $H$ of $G$ is an \emph{induced subgraph }if every pair of vertices in $H$ which are adjacent in $G$ are also adjacent in $H$, and let $G[X]$ denote the subgraph \textit{induced} by $X$.  For a vertex $ x\in V(G) $, the neighborhood of $ x $ in $G$ is denoted by $N_G(x)$. The \textit{degree} of $ x $ in $ G $, denoted by $ d_G(x)$, is the size of $ N_G(x) $.  For non-empty subset $ X,Y \subseteq V(G) $, let $E_G(X,Y)$ denote the set of all edges in $G$, with one endpoint in $X$ and one endpoint in $Y$,  and $e_G(X,Y)=|E_G (X,Y)|$ denote the number of edges with one endpoint in $X$ and one endpoint in $Y$. When $X=Y$, the respective notations are $E_G(X)$ and $e_G(X)$ for the sake of simplicity. For any pair $ \{x,y\}\in {V(G)\choose 2} $, define $ N_G(x,y) $ as the intersection of the neighborhoods of $ x $ and $ y $, i.e., $ N_G(x,y):=N_G(x)\cap N_G(y) $.

	If $H$ and $G$ are graphs and $G$ does not contain $H$ as a subgraph, we shall say that $G$ is $H$-free. Given integers $ n\ge p\ge 1 $, let $ T_{n,p} $ denote the \textit{Tur\'an graph}, i.e., the complete $ p $-partite graph on $ n  $ vertices where each part has either $ \lfloor n/p\rfloor $ or $ \lceil n/p \rceil  $ vertices and the edge set consists of all pairs joining distinct parts. Let $t_p(n)$ denote the number of edges in $ T_{n,p} $. Let $K_n$ denote the complete graph with $ n $ vertices, or an \(n\)-clique. Let $[n]$ denote the  set $\{1,2, \cdots ,n \}$. For a given  set $S$ and a positive integer $k$, we use ${S\choose k}$ to denote the collection of all possible $k$-element subsets of $S$.
	
	
	For two vertex-disjoint graphs $G,H$, the \textit{join} of $G$ and $H$, denoted by $G \lor H$, is the graph obtained from $G \cup H$ by adding edges joining every vertex of $G$ to every vertex of $H$. An independent vertex set of $ G $ is a subset of the vertices, no two of which are adjacent. 
	
	An $r$-\textit{edge-coloring} of a graph is an assignment of $r$ colors to the edges of the graph. An \textit{exactly $r$-edge-coloring} of a graph is an $r$-edge-coloring that uses all $r$ colors. An edge-colored graph is called \textit{rainbow} if all edges have distinct colors. Given a positive integer $ n $ and a graph set $ \mathcal{G} $, the \textit{anti-Ramsey number} $ ar(n,\mathcal{G}) $ is the minimum number of colors $r$ such that each edge-coloring of $K_n$ with exactly $r$ colors contains a rainbow copy of $G \in \mathcal{G}$. When $\mathcal{G}=\{G\}$, we denote $ar(n,\mathcal{G})$  by $ ar(n,G) $ for simplicity. The \textit{Tur\'an number} $ \ex(n,G) $ is the maximum number of edges of a graph on $ n $ vertices containing no subgraph isomorphic to $ G $. 	 A
	graph $H$ on $n$ vertices with $\ex(n, G)$ edges and without a copy of $G$ is called an extremal graph for $G$. We use $EX(n,G)$ to denote the set of extremal graphs for $G$, i.e.
	\[
	EX(n,G):=\{H\ |\ |V(H)|=n, e(H)= \ex(n,G), \mbox{ and $H$ is $G$-free}\}.
	\]
	
	The value of $ar(n,G)$ is closely related to the Tur\'an number $\ex(n,G)$ as the following inequality
	\begin{align*}\label{low-upp}
		2+\ex(n,\G) \leq ar(n,G) \leq 1+\ex(n,G),
	\end{align*}
	where $\G=\{G-e\ |\ e\in E(G)\}$.  
	
	Let $ tK_k $ denote \( t \) pairwise vertex-disjoint \( k \)-cliques. Let $I_k(G)$ denote the maximum number of vertex-disjoint $ k $-cliques in a graph $G$. In 1959, Erd\H{o}s and Gallai\cite{erdos1959} determined $ \ex(n,kK_2) $ for all positive integers $n$ and $k$. Later, Erd\H{o}s\cite{erdos1962} established that $ \ex(n,(t+1)K_3)=e(K_t\vee T_{n-t,2}) $ for $ n>400t^2 $.
	Moon \cite{Moon1968} further proved that $ \ex(n,(t+1)K_3)=e(K_t\vee T_{n-t,2})
	$, and $ K_t\vee T_{n-t,2} $ is the unique
	extremal graph that contains no copy of $ (t+1)K_3 $ for $ n>9/2t+4 $. Moon \cite{Moon1968} (under the condition that 
	$n-t$ is divisible by $ k-1$) and Simonovits \cite{Simo1996} demonstrated that $ K_t \lor T_{n-t,k-1} $ is the unique extremal graph that contains no copy  of $ (t+1)K_k $ for sufficiently large $ n $.  Recently, Chen, Lu and Yuan \cite{chen2022} determined \(ex(n,2K_{p+1})\) for all positive integers \(n\) and \(p\). Zhang \cite{zhangj} determined the value of \(ex(n,3K_{p+1})\) for all \(n\) and characterized \(EX(t(p+1), tK_{p+1})\) for all \(t\) and \(p\). Zhang and
	Yin \cite{zhangl} also determined the value of \(ex(n,3K_{p+1})\) for all \(n\), and they \cite{zhangL}  determined
	the value of \(ex(n, K_{p+1}\cup K_q)\) for \(q=2,3\) and \(p \geq q\). Hu\cite{Hu}  determined the value of \(ex(n, K_{p+1}\cup K_q)\) for all \(p \geq q\) and Luo \cite{Luo2025} characterized \(Ex(n, K_{p+1}\cup K_q)\)
	for all \(p \geq q\).
	\begin{theorem}[Moon,\cite{Moon1968}]\label{extremal}
		If $I_k(G)=t$, where $k\geq 3$ and $ n>\frac{1}{2}t(k^3-k^2+1)+\frac{1}{2}(3k-5)(k-1) $, then $$ e(G)\leq {t\choose 2}+t(n-t)+\frac{k-2}{2(k-1)}(n-t)^2. $$
		Equality holds if and only if $n-t$ is a multiple of $k-1$ and $G$ consists of a complete $t$-graph each vertex of which is joined to each  vertex of a graph $ T_{n-t,k-1} $.
	\end{theorem}
	Furthermore, 
	\[e(T_{n-t,k-1})=t_{k-1}(n-t)=\frac{k-2}{2(k-1)}(n-t)^2-\epsilon\]
	where $ \epsilon=\frac{l(k-1-l)}{2(k-1)} $ for $ l\in\{0\}\cup[k-2] $ with $ l\equiv (n-t) \mod (k-1) $. It follows that $ 0\leq \epsilon\leq \frac{k-1}{8} $, and $ \epsilon=0 $ if and only if $ n-t $ is divisible by $ k-1 $.
	
	\begin{lemma}[Zhang,\cite{zhangj}]\label{zhang}
		Let \(H_{p+1}(n)\) be an extremal graph for \(tK_{p+1}\), \(T_{n-(t-1),p}^{(t-1)}=K_{t-1}\vee T_{n-(t-1),p}\) and \(n_0\geq t(p+1)\), where \(p\geq 1\) and \(t\geq 2\). If \(ex(n_0,tK_{p+1})=e(T_{n-(t-1),p}^{(t-1)})\), then \(ex(n, tK_{p+1})=e(T_{n-(t-1),p}^{(t-1)})\) for any \(n\geq n_0\).
	\end{lemma}

	\begin{lemma}[Moon,\cite{Moon1968}]\label{gamma}
		If $I_{k-1}(G)=h$ and $I_k(G)=0$, where $ k\geq 3 $, then $e(G)\leq h(n-h)+t_{k-2}(n-h)$, with equality holding only if $G$ consists of $h$ vertices each of which is joined to each vertex of a graph $ T_{n-h,k-2} $.
	\end{lemma}
	
	Here, we focus primarily on the anti-Ramsey problem for graphs. The anti-Ramsey numbers for matchings in the complete graph $ K_n $ were independently determined by Schiermeyer \cite{Schi2004} and Chen, Li and Tu \cite{chen2009}. Haas and Young \cite{Haas2012} established the anti-Ramsey number for perfect matchings in complete graphs. Jahanbekam and West\cite{Jaha2016} derived the anti-Ramsey numbers for $ t $ edge-disjoint perfect matchings in $ K_n $ for $ n \geq 4t+10 $.
	Gilboa and Roditty \cite{Gilboa} determined the anti-Ramsey numbers of \( kP_3\cup tK_2 \), \( P_4\cup tK_2 \), \( K_3\cup tK_2 \), \( kP_3 \) and \( P_k\cup tP_3 \) in
	\(K_n\) for large enough \(n\). Jin and Gu \cite{JinGu}
	improved the result for \( K_3\cup tK_2 \) and solved the problem for \( n \geq 2t + 3 \). Also, the anti-Ramsey number of \(K_4 \cup tK_2 \) and
	\(P_4 \cup tK_2 \) were determined in \cite{JinGu}\cite{JinJie}, respectively, for \(n \geq 2t + 4\). He and Jin \cite{He} determined \( ar(n,P_3\cup tK_2)\)  for \(n\geq 2t+3\) and \( ar(n,2P_3\cup tK_2)\)  for any integers \(t \geq 2\) and \(n\geq 2t+7 \). 
	
	It is worth noting that  Erd\H{o}s, Simonovits and S\'os \cite{Erdos1973}  proved the existence of a threshold $n_0(p)$ such that $ar(n,K_p)=t_{p-1}(n)+2$ for $n> n_0(p)$ and \(p\geq 4\), and \(ar(n,K_3)=n\) for \(p=3\). Montellano-Ballesteros \cite{Mon-Ball2005} and Neumann-Lara \cite{Mon-Ball2002} extended this result to all values of $n$ and $p$ with $n> p\geq 3$.
	Yuan and Zhang \cite{Yuan} provided exact results for $ ar(n,tK_3) $ when $ n $ is sufficiently large. Subsequently Wu and Zhang et al.\cite{Wufangfang} improved the result of Yuan and Zhang \cite{Yuan} by extending the range of 
	$n $ from ``sufficiently large" to $ n\geq 2k^2-k+2 $.  Yuan and Zhang\cite{Yuan} further provided the exact results for $ ar(n,tK_k) $ for $ k\geq 3 $ when $ n $ is sufficiently large. In this work, we aim to establish the following theorem.
	
	\begin{theorem}\label{maintheorem}
		Let $ n,k,t $ be integers such that $ t\geq 0 $, $ k\geq 4 $ and $n\geq 2k^6+2k^3t^2+2t^2 $. The following holds
		$$ar(n,(t+2)K_k)={t\choose 2}+t(n-t)+t_{k-1}(n-t)+2.$$
	\end{theorem} 
\noindent\textbf{Remark.}
For $t\ge1$, let $n_0$
be the smallest integer such that
\(
n_0>
\frac{t(k^3-k^2+1)+(3k-5)(k-1)}{2}
\)
and $n_0-t\equiv0\pmod{k-1}$.
Since the upper bound in Theorem 1 is
increasing with $I_k(G)\le t$, Theorem 1
yields
\(\operatorname{ex}(n_0,(t+1)K_k)
=e(K_t\vee T_{n_0-t,k-1}).\)
By Lemma \ref{zhang}, this equality extends from \(n_0\) to every \(n\ge n_0\).
Consequently, for \(n\ge n_0\), we have \(ex(n,(t+1)K_k)
=
e\bigl(K_t\vee T_{n-t,k-1}\bigr).\)
The case $t=0$ follows
from Tur\'an's theorem.

	\section{Preliminaries}
	Let $ q $ be a positive integer, and let $ X $ and $ Y $ be two disjoint vertex subsets of $ V(G) $. We say that $ X $ \textit{dominates} $Y$ with \textit{q-deficiency} if $|N_{G}(x)\cap Y|\geq |Y|-q $ for every $ x\in X $. Let $ V_1,..., V_m  $ be pairwise disjoint subsets of $ V(G) $. We say that $ \{V_1,..., V_m\} $ is \textit{q-deficiency complete} if $ V_i $ dominates $ V_j $ with $ q $-deficiency for every pair $ i\ne j $, where $ i,j=1,2,...,m $.
	\begin{lemma}[Chen et al., \cite{chen2003}]\label{k cliques}
		Let $G$ be a graph and $ Y_1,Y_2,...,Y_m $ be $m$ vertex disjoint subsets of $ V(G) $ and $ Y_0\subseteq V(G)\backslash\bigcup_{i=1}^mY_i $ such that $ |Y_i|\geq (i-1)q+l $ for each $ i\in[m] $. If $ Y_i $ dominates $ Y_j $ with $q$-deficiency for each $ i\in[m], j\in\{0\}\cup[m]$ and $i\ne j$, then, there are $l$ vertex disjoint cliques $ C_1,C_2,...,C_l $ satisfying $ |C_i|=m $ and $ |C_i\cap Y_j|=1 $ for each $i, j\geq 1$. Furthermore, if $ |Y_0|\geq mq+l $, then there are $l$ vertex disjoint cliques $ D_1,D_2,...,D_l $ with the property that $ |D_i|=m+1 $ and $ |D_i\cap Y_j|=1 $ for each $i\in[l]$ and $j\in\{0\}\cup[m]$.
	\end{lemma}	
	
	The next lemma gives a stability-type structural description of
near-extremal \(K_k\)-free graphs. It shows that such a graph contains
a large almost \((k-1)\)-partite core. The lower bound on \(n\) is used
only to guarantee sufficiently many vertex-disjoint \((k-2)\)-cliques
in the required common neighborhoods.

	\begin{lemma}\label{mainlemma}
		Let \(G\) be a \(K_k\)-free graph with \(n\) vertices, where \(k\geq 4\) and \(t\geq 0\). Suppose that \(n\geq  2k^6+2k^3t^2+2t^2-k(t+1)\) and that \[e(G)\geq\frac{k-2}{2(k-1)}n^2-\frac{1}{k-1}n-t+1-\frac{k-1}{8}.  \]
		Then \(G\) contains \(k-1\) pairwise disjoint independent sets \(X_1,...,X_{k-1}\) such that, for every \(i\in[k-1]\), 
		\(|X_i|\geq \frac{n}{k-1}-\frac{(k-2)n}{2(k-1)^3}-k-2k(k-1)\). Moreover, for each pair $ \{x,y\}\in {X_1\choose 2} $, the set $ N_G(x,y)\cap  (\bigcup_{i=2}^{k-1}X_i) $ contains at least $ 2k(t+1) $ vertex-disjoint $ (k-2) $-cliques.
	\end{lemma}
	
	\pf
	Let $ L:=\{v\in V(G)\ |\  d_G(v)\leq \frac{k-2}{k-1}n-\frac{n}{2(k-1)^3}\}$. We first show that \(L\) is small. 
	
	\medskip
	\textbf{Claim 1.}~$|L|<2k(k-1)$. 
	\medskip
	
	Suppose, to the contrary, that $ |L|\geq 2k(k-1) $. Choose a subset $ L'\subseteq L $ with $ |L'|=2k(k-1) $. Then 
	\begin{align*}
		e(G-L')\geq & e(G)-\sum_{v\in L'}d_G(v)\\
		\geq & \frac{k-2}{2(k-1)}n^2-\frac{n}{k-1}-t+1-\frac{k-1}{8}-2k(k-1)\left(\frac{k-2}{k-1}n-\frac{n}{2(k-1)^3}\right)\\
		= & \frac{k-2}{2(k-1)}(n-2k(k-1))^2-2k^2(k-1)(k-2)-t+1-\frac{k-1}{8}+\frac{n}{(k-1)^2}.
	\end{align*}                                      
	Since \[\frac{n}{(k-1)^2}>2k^2(k-1)(k-2)+t-1+\frac{k-1}{8},\] we obtain \[e(G-L')>\frac{k-2}{2(k-1)}(n-2k(k-1))^2.\]
	By Tur\'an's Theorem, the graph $ G-L' $ contains a copy of $ K_k $ , contradicting the assumption that $ G$ is $ K_k $-free. This completes the proof of Claim 1.
	
	\medskip
	
	By Claim 1, we have \(|L|<2k(k-1)\). Furthermore, 
	\begin{align*}
		e(G-L)\geq& e(G)-|L|\left(\frac{k-2}{k-1}n-\frac{n}{2(k-1)^3}\right)\\
		\geq& \frac{k-2}{2(k-1)}(n-|L|)^2-\frac{k-2}{2(k-1)}|L|^2-\frac{n}{k-1}-t+1-\frac{k-1}{8}+\frac{n}{2(k-1)^3}|L|.
	\end{align*}
	On the other hand, by Tur\'an's Theorem,  \[ex(n-|L|, K_{k-1})\leq\frac{k-3}{2(k-2)}(n-|L|)^2.\] Therefore, one can derive that
	\begin{align*}
		e(G-L)-\ex(n-|L|, K_{k-1})&\geq \frac{n^2}{2(k-1)(k-2)}-\frac{(k-2)^2-1}{2(k-1)(k-2)}|L|^2\\&-\frac{n}{k-1}-t+1-\frac{k-1}{8}-\frac{2k^2-5k+4}{2(k-1)^3(k-2)}n|L|\\&> 0,
	\end{align*}
	where the last inequality follows from \(|L|<2k(k-1)\) and the assumed lower bound on \(n\). 
	Hence \(e(G-L)>ex(n-|L|, K_{k-1})\), and consequently $ G-L $ contains a $ (k-1) $-clique. Let \(R\) denote this $ (k-1) $-clique  with  vertex set \(V(R)=\{v_1,...,v_{k-1}\}.\) 
	
	For each $ i\in[k-1]$, define $$  X_i: =\bigcap_{j\ne i}N_G(v_j)\backslash(L\cup V(R)). $$ Since  $ G $ is $ K_k $-free, each $ X_i $ is  independent, and the sets \(X_1,\ldots, X_{k-1}\) are pairwise disjoint. Indeed, if  $ uv\in E(G[X_i]) $, then \((V(R)\backslash\{v_i\})\cup \{u,v\}\) would span a copy of $ K_k $. Similarly, if some vertex \(u\) belonged to \(X_i\cap X_j\) for $ i\ne j $, then \(V(R)\cup\{u\}\) would span a copy of $ K_k $.

	For every $ v\in V(G)-L $, we have
	\begin{equation}\label{degreeD}
		d_G(v) > \frac{k-2}{k-1}n-\frac{n}{2(k-1)^3}.
	\end{equation}
	Thus, for each $ i\in [k-1]$, 
	\begin{align*}
		|X_i\cup L\cup V(R)|\geq&  n-(k-2)\left( n-\frac{k-2}{k-1}n+\frac{n}{2(k-1)^3} \right)\\
		=& \frac{n}{k-1}-\frac{(k-2)n}{2(k-1)^3}.
	\end{align*}
	Since \(|L|\leq 2k(k-1)\) and  \(|V(R)|=k-1\), it follows that 
	\begin{equation}\label{X_i}
		|X_i|\geq\frac{n}{k-1}-\frac{(k-2)n}{2(k-1)^3}-k-2k(k-1).
	\end{equation}
	
	\medskip
	\textbf{Claim 2.}~For every pair $ \{x,y\}\in {X_1\choose 2} $, the graph \(	G\left[N_G(x,y)\cap\left(\bigcup_{i=2}^{k-1}X_i\right)\right]\) contains at least $ 2k(t+1) $ pairwise vertex-disjoint copies of
\(K_{k-2}\).
	\medskip
	
	Fix distinct \(i,j\in[k-1]\). For every $ x\in X_i $, since \(X_i\) is independent, inequalities (1) and (2) give
	\begin{align*}
		|N_G(x)\cap X_j|&
		\geq d_G(x)-(n-|X_i|-|X_j|)\\
		&=|X_j|-(n-|X_i|-d_G(x))\\
		&\geq |X_j|-(\frac{n}{2(k-1)^2}+2k^2-k).	
	\end{align*}
	Set \(q_0:=\frac{n}{2(k-1)^2}+2k^2-k\) and \(q=\lfloor q_0\rfloor\). Then 
	\begin{equation}\label{X_i-defici}
		|N_G(x)\cap X_j|\geq |X_j|-q,
	\end{equation}
	for all distinct \(i,j\in[k-1]\) and all \(x\in X_i\).
	
	Now fix  $ \{x,y\}\in{X_1\choose 2 } $. For each \(i\in\{2,...,k-1\}\), inequality (\ref{X_i-defici}) yields
	\[ |N_G(x,y)\cap X_i|\geq|X_i|-2q. \]
	Using (\ref{X_i}), we obtain
	\begin{align*} |N_G(x,y)\cap X_i|&\geq \frac{n}{k-1}-\frac{(k-2)n}{2(k-1)^3}-k-2k(k-1)-2\left( \frac{n}{2(k-1)^2}+2k^2-k\right)\\
		&=\frac{2k^2-7k+6}{2(k-1)^3}n-6k^2+3k\\
		&>(k-3)q+2k(t+1),
	\end{align*}
	where the last inequality follows from the assumed lower bound on \(n\).

	Let \(m:=k-2\). Let \(Y_i=N_G(x,y)\cap X_i\) for \(i\in \{2,\dots,k-1\}\). Then each \(Y_i\) has size at least \((m-1)q+2k(t+1)\) and by (\ref{X_i-defici}), \(Y_i\) dominates \(Y_j\) with \(q\)-deficiency  where \(i>0\) and \(i\ne j\).
	Applying Lemma \ref{k cliques} with \(l=2k(t+1)\), we obtain \(2k(t+1)\) pairwise vertex-disjoint \((k-2)\)-cliques in $ Y_2\cup\cdots\cup Y_{k-1}$.
	This completes the proof of Claim 2.
	\medskip\qed

	\begin{lemma}\label{low-bound}
		Let $ t\geq 0 $ , $ k\geq 4 $, and $ n\geq (t+2)k $. Then, the following inequality holds:
		$$ar(n,(t+2)K_k)\geq{t\choose 2}+t(n-t)+t_{k-1}(n-t)+2.$$
	\end{lemma}
	\pf Let $V(K_n)=\{x_1,...,x_n\}$. Consider the subgraph $ K_t\vee T_{n-t,k-1}$ of $K_n$, where $ T_{n-t,k-1}$ is the Tur\'an graph on $ n-t $ vertices. Assign distinct colors to all edges of $ K_t\vee T_{n-t,k-1} $, and assign one additional common color, say color \(0\), to all remaining edges of \(K_n\). This is an edge-coloring of \(K_n\) using exactly \({t\choose 2}+t(n-t)+t_{k-1}(n-t)+1\) colors. 
	
	We claim that this coloring contains no rainbow copy of \((t+2)K_k\). Indeed, since \(T_{n-t,k-1}\) is \(K_k\)-free, every copy of \(K_k\) contained entirely in \(K_t\vee T_{n-t,k-1}\) must use at least one vertex from the \(K_t\)-part. Hence there are at most \(t\) pairwise vertex-disjoint such copies.
	
	On the other hand, all edges outside \(K_t\vee T_{n-t,k-1}\) have the same color \(0\). Thus, in any rainbow subgraph, at most one edge of color \(0\) can appear. Consequently, among any family of pairwise vertex-disjoint rainbow \(K_k\)'s, at most one clique can use an  edge outside \(K_t\vee T_{n-t,k-1}\). All remaining rainbow \(K_k\)'s must lie inside \(K_t\vee T_{n-t,k-1}\), and therefore there can be at most \(t\) of them. Hence this coloring contains at most \(t+1\) pairwise vertex-disjoint rainbow copies of \(K_k\), and so it contains no rainbow \((t+2)K_k\).
	
	Therefore $ ar(n, (t+2)K_k)\geq {t\choose 2}+t(n-t)+t_{k-1}(n-t)+2. $ \qed

	\section{Proof of Theorem \ref{maintheorem}}

	By Lemma \ref{low-bound}, we have $ ar(n,(t+2)K_k)\geq {t\choose 2}+t(n-t)+t_{k-1}(n-t)+2 $. Thus the lower bound follows.
	
	We prove the upper bound by contradiction. Assume that the result does not hold. 	Let \(c(n,t)={t\choose 2}+t(n-t)+t_{k-1}(n-t)+2\). Suppose that there exists a surjective edge-coloring	
	\(c:E(K_n)\to [c(n,t)]\) such that the resulting edge-colored complete graph \(H\) contains no rainbow copy of $(t+2)K_k$. Let $G$ be a rainbow spanning subgraph of $K_n$ containing exactly one edge of each color. Then
	\(
	e(G)=c(n,t),
	\)
	and since every copy of $(t+2)K_k$ in $G$ would be rainbow in \(H\), the graph $G$ is $(t+2)K_k$-free. For an edge subset $ Q\subseteq E(G) $, define $c(Q):=\{c(e)\ |\ e\in Q\}$. 
	
	By the exact Tur\'an result for vertex-disjoint cliques, which follows from Theorem 1 together with Lemma 2 in the present range of $n$, we have\[
	\operatorname{ex}(n,(t+1)K_k)
	=
	e(K_t\vee T_{n-t,k-1})
	=
{t\choose 2}+t(n-t)+t_{k-1}(n-t).
	\]
	Thus
	\[
	e(G)=\operatorname{ex}(n,(t+1)K_k)+2>
	\operatorname{ex}(n,(t+1)K_k).
	\]
	Therefore $G$ contains $t+1$ pairwise vertex-disjoint copies of \(k\)-cliques. Since $G$ is $(t+2)K_k$-free, it follows that
	\(I_k(G)=t+1.\)

	Let $M=\{M_1,...,M_{t+1}\}$ denote a family of $ t+1 $ pairwise vertex-disjoint copies of \(k\)-cliques in $G$. For each \(i\in[t+1]\), write  $  V(M_i)=\{x_1^i,x_2^i,...,x_k^i\} $.	
	Let \(D=G-\bigcup_{i=1}^{t+1}V(M_i)\)  be the subgraph induced by the remaining $ n-k(t+1) $ vertices. Then $D$ is $K_k$-free, otherwise, a copy of $K_k$ in $D$, together with $M_1,\ldots,M_{t+1}$, would form a copy of $(t+2)K_k$ in $G$. We may assume that both $ V(M) $ and $ V(D) $ are not empty.
	
	We shall say that a vertex $u$ is \emph{friendly} with a \((k-1)\)-clique $R$ if $u$ is adjacent to every vertex of $R$. The following simple observation will be used repeatedly.
	
	\medskip
	\textbf{Claim 3.}~For every $i\in[t+1]$, there do not exist two vertex-disjoint $(k-1)$-cliques $R_1,R_2\subseteq D$ and two distinct vertices $u,v\in V(M_i)$ such that $u$ is friendly with $R_1$ and $v$ is friendly with $R_2$.
	\medskip
	
	If such $R_1,R_2,u,v$ existed, then \(\bigl(M \setminus\{M_i\}\bigr)\cup (\{u\}\vee R_1)\cup (\{v\}\vee R_2)\)
	would contain $t+2$ pairwise vertex-disjoint copies of $K_k$, contradicting the fact that $G$ is $(t+2)K_k$-free. This completes the proof of Claim 3.
	\medskip

	The \(k\)-cliques of $M$ may be partitioned into two subsets as follows.
	Let $ A $ be the set of all cliques  $ M_i\in M $ for which there exists a vertex $ x_k^i \in V(M_i)$, that is friendly with at least $ k-1 $ pairwise vertex-disjoint  \((k-1)\)-cliques in $D$. Let  \(B:=M\backslash A,\ a:=|A|,\  \ b=|B|.\)  Thus \(a+b=t+1\). For convenience, write \(V(A):=\bigcup_{M_i\in A}V(M_i),\ 
	V(B):=\bigcup_{M_i\in B}V(M_i).\)

	We first estimate the number of edges between $V(A)$ and $D$. Fix $M_i\in A$ and its distinguished vertex $x^i_k$. We claim that no vertex $w\in V(D)$ is friendly with the clique $M_i-x^i_k$. Indeed, if such a vertex $w$ existed, then, since $x^i_k$ is friendly with at least $k-1$ pairwise vertex-disjoint $(k-1)$-cliques in $D$, we choose one of these cliques, say $R$, with $w\notin V(R)$. Then
	\(\bigl( M\setminus\{M_i\}\bigr)
	\cup \bigl(\{w\}\vee (M_i\backslash \{x_k^i\})\bigr)
	\cup \bigl(\{x^i_k\}\vee R\bigr)\)
	would contain $t+2$ pairwise vertex-disjoint copies of $K_k$, a contradiction. Consequently, each vertex of $D$ sends at most $k-1$ edges to $V(M_i)$. Summing over all cliques in $A$, we obtain
	\begin{equation}\label{eq:A-D}
		e_G(V(A),V(D))\leq (k-1)a\bigl(n-k(t+1)\bigr).
	\end{equation}
	
	Next we estimate the number of edges inside $V(A)$. 
	
	\medskip
	\textbf{Claim 4.}~Let \(M_i,M_j\in A\) be distinct. Then no vertex of $M_i-x^i_k$ is friendly with $M_j-x^j_k$.
	\medskip
    
	 Suppose to the contrary that some vertex \(u\in M_i-x^i_k\) is friendly with $M_j-x^j_k$.
	Since \(M_i,M_j\in A\), there exist two families \(\mathcal R_i=\{R_i^1,\ldots,R_i^{k-1}\}
	\) and \(\mathcal R_j=\{R_j^1,\ldots,R_j^{k-1}\}\)
	of pairwise vertex-disjoint \((k-1)\)-cliques in \(D\) such that every member of \(\mathcal R_i\) is friendly with \(x_k^i\), and every member of \(\mathcal R_j\) is friendly with \(x_k^j\).
	
	If there exist \(R_i^p\in\mathcal R_i\) and \(R_j^q\in\mathcal R_j\) with
	\(V(R_i^p)\cap V(R_j^q)=\varnothing \), 
	then \[(M\setminus\{M_i,M_j\})
	\cup \bigl(\{u\}\vee(M_j-x^j_k)\bigr)
	\cup \bigl(\{x^i_k\}\vee R_i^p\bigr)
	\cup \bigl(\{x^j_k\}\vee R_j^q\bigr)\]
	contains \(t+2\) pairwise vertex-disjoint copies of \(K_k\), a contradiction.
	
	Hence we may assume that every member of \(\mathcal R_i\) intersects every member of \(\mathcal R_j\).
	Fix \(R_i^p\in\mathcal R_i\). Since the cliques in \(\mathcal R_j\) are pairwise vertex-disjoint and \(|R_i^p|=k-1\), while \(R_i^p\) intersects each of the \(k-1\) cliques \(R_j^1,\ldots,R_j^{k-1}\), it follows that \(R_i^p\) meets each \(R_j^q\) in exactly one vertex. Consequently, \(V(R_i^p)\subseteq \bigcup_{q=1}^{k-1}V(R_j^q)\). 
	Thus \(R_i^p\) is also friendly with \(x^j_k\).
	
	Now choose two distinct vertex-disjoint cliques \(R_i^p,R_i^{p'}\in\mathcal R_i\).  Both are friendly with \(x^i_k\) and  with \(x^j_k\).
	Therefore,
	\[
	(M\setminus{M_i,M_j})
	\cup \bigl(\{u\}\vee (M_j-x_k^j)\bigr)
	\cup \bigl({x_k^i}\vee R_i^p\bigr)
	\cup \bigl({x_k^j}\vee R_i^{p'}\bigr)
	\]
	would contain $t+2$ pairwise vertex-disjoint copies of $K_k$, contradicting the assumption. This completes the proof of Claim 4.
	\medskip
	
	By Claim 4, for every pair $\{M_i,M_j\}\subseteq A$, at least $k-1$ edges between $M_i-x^i_k$ and $M_j-x^j_k$ are missing. Hence
	\begin{equation}\label{eq:A-inside}
		e(G[V(A)])\leq {ka\choose 2}-(k-1){a\choose 2}.
	\end{equation}
	In particular,
	\begin{equation}\label{eq:M-inside}
		e(G[V( M)])\leq {k(t+1)\choose 2}-(k-1){a\choose 2}.
	\end{equation}

	Let
	\(
	\gamma:=I_{k-1}(D),
	\)
	and let $\mathcal R=\{R_1,\ldots,R_\gamma\}$ be a maximum family of $\gamma$ pairwise vertex-disjoint $(k-1)$-cliques in $D$. Since $D$ is $K_k$-free, it follows from the Lemma \ref{gamma} that
	\begin{align}\label{eq:D}
		e(D)\leq \gamma\bigl(n-k(t+1)- \gamma\bigr)+t_{k-2}\bigl(n-k(t+1)-\gamma\bigr).
	\end{align}

	We next estimate the number of edges between \(V(B)\) and \(V(D)\). Fix a clique \(M_i\in B\), and define \(\mathcal F_i:=\{	R\in\mathcal R\ |\ \text{some vertex of } M_i \text{ is friendly with  } R\}.\) Let \(h:=|\mathcal F_i|\).

	
	We distinguish the following three cases according to the value of \(h\).
	If \(h=0\), then no member of \(\mathcal R\) is friendly with any vertex of \(M_i\). Hence every vertex of \(M_i\) has at most \(k-2\) neighbors in every member of \(\mathcal R\), and therefore
	\[
	e_G\bigl(V(M_i),\bigcup_{R\in\mathcal R}V(R)\bigr)
	\leq \gamma k(k-2).
	\]
	If \(h=1\), then the unique clique in \(\mathcal F_i\) contributes at most \(k(k-1)\) edges to \(V(M_i)\), and every member of \(\mathcal R\setminus\mathcal F_i\) contributes at most \(k(k-2)\) edges. Thus
	\[
	\begin{aligned}
		e_G\bigl(V(M_i),\bigcup_{R\in\mathcal R}V(R)\bigr)
		\leq (\gamma-1)k(k-2)+k(k-1)\
		=\gamma k(k-2)+k.
	\end{aligned}
	\]
	Suppose now that \(h\ge2\). Choose two distinct members \(R_1,R_2\in\mathcal F_i\). By Claim~3, the same  vertex \(x\in V(M_i)\) must be friendly with both \(R_1\) and \(R_2\), which implies that every member of \(\mathcal F_i\) is friendly with \(x\).
	Furthermore, no vertex of \(V(M_i)\setminus{x}\) is friendly with any member of \(\mathcal F_i\). Moreover since \(M_i\notin A\) and the members of \(\mathcal R\) are pairwise vertex-disjoint, the vertex \(x\) can not be friendly with \(k-1\) members of \(\mathcal R\). Thus \(2\leq h\leq k-2.\)	
	For each \(R\in\mathcal F_i\), the vertex \(x\) is adjacent to all \((k-1)\) vertices of \(R\), while each of the remaining \(k-1\) vertices of \(M_i\) has at most \(k-2\) neighbors in \(R\). It follows that
	
	\[
	e_G\bigl(V(R), V(M_i)\bigr)\leq(k-1)+(k-1)(k-2)=(k-1)^2.
	\]
	On the other hand, every member of \(\mathcal R\setminus\mathcal F_i\) contributes at most \(k(k-2)\) edges to \(V(M_i)\). Therefore,
	\[
	e_G\bigl(V(M_i),\bigcup_{R\in\mathcal R}V(R)\bigr)
	\leq (\gamma-h)k(k-2)+h(k-1)^2\
	=\gamma k(k-2)+h\
	\leq \gamma k(k-2)+k-2.\]
	
	Combining the three cases, we obtain the uniform bound
	\[
	e_G\bigl(V(M_i),\bigcup_{R\in\mathcal R}V(R)\bigr)
	\le \gamma k(k-2)+k.
	\]
	
	The number of vertices of \(D\) outside  \(\bigcup_{R\in\mathcal R}V(R)\) is
	\(n-k(t+1)-(k-1)\gamma\) and these vertices contribute at most \(k\bigl(n-k(t+1)-(k-1)\gamma\bigr)\)
	edges to \(V(M_i)\). Consequently,
	\begin{align}
		e_G\bigl(V(M_i),V(D)\bigr)
		\leq
		k\bigl(n-k(t+1)-(k-1)\gamma\bigr)
		+\gamma k(k-2)+k \notag\
		=
		k\bigl(n-k(t+1)-\gamma+1\bigr).
		\label{eq}
	\end{align}
	Since \(k\ge4\), this implies that
	\begin{equation}\label{eq-M-i-D}
		e_G(V(M_i),V(D))
		\leq
		k\bigl(n-k(t+1)-\gamma+2\bigr)-3.
	\end{equation}
	Therefore, summing over all \(M_i\in B\), we obtain
	\begin{equation}\label{eq:B-D}
		e_G(V(B),V(D))
		\le
		b\left[
		k\bigl(n-k(t+1)-\gamma+2\bigr)-3
		\right].
	\end{equation}

	Combining \eqref{eq:A-D}, \eqref{eq:M-inside}, \eqref{eq:D}, and \eqref{eq:B-D}, we can determine the number of edges in $G$ as follows: 
	\begin{align*}    e(G)&=e(G[V(M)])+e_G(V(A),V(D))+e_G(V(B),V(D))+e(D)\\
		&\leq{k(t+1)\choose2}-(k-1){a\choose2}+(k-1)a(n-k(t+1))+kb\left( n-k(t+1)-\gamma+2\right)-3b\\&+\gamma(n-k(t+1)-\gamma)+t_{k-2}(n-k(t+1)-\gamma).\\
	\end{align*}
	Using
	\(
	t_{k-2}(m)\le \frac{k-3}{2(k-2)}m^2,
	\)
	and writing $n':=n-k(t+1)$, the number of edges of \(G\)  is at most
	\begin{align*}
		\Phi(a,\gamma)
		&:={k(t+1)\choose 2}-(k-1){a\choose 2}+(k-1)an'\\
		&\quad +(t+1-a)\bigl[k(n'-\gamma+2)-3\bigr]
		+\gamma(n'-\gamma)
		+\frac{k-3}{2(k-2)}(n'-\gamma)^2.
	\end{align*}

	The preceding estimates are useful only if most cliques of \(M\) belong to \(A\). We now prove precisely this. 
	
	\medskip
	\textbf{Claim 5.}~ $a\geq t$.
	\medskip 
	
If \(t=0\), the claim is immediate. Assume \(t\ge1\), and suppose to the contrary that $0\leq a\leq t-1$.		
	For fixed \(a\), the function \(\Phi(a,\gamma)\) is a concave quadratic polynomial in $\gamma$, and its maximum over the real line is attained at
	\(\gamma_0=\dfrac{n'-k(k-2)(t+1-a)}{k-1}.\)
	Hence \(e(G)\leq \Phi(a,\gamma_0)=:\Psi(a).\)
	Since the coefficient of $a^2$ in $\Psi(a)$ is 
	\(
	\frac{k(k-1)(k-2)-1}{2(k-1)}>0,
	\)
	$\Psi(a)$ is convex on \(0\leq a \leq t-1\). Moreover,
	\[
	\Psi(t-1)-\Psi(0)
	=\frac{(t-1)\left[2n-(k^3-k^2+1)t-3k^3+4k^2+4k-4\right]}{2(k-1)}\geq 0.
	\]
	by the assumed lower bound on $n$. Therefore, \(\Psi(a)\leq \Psi(t-1)\) for \(0\le a\le t-1.\)
	A direct calculation gives
	\[
	\Psi(t-1)
	=\frac{k-2}{2(k-1)}n^2+\frac{t-1}{k-1}n
	+\frac{4k^3+4k^2t-2k^2-5kt-13k-t^2+3t+10}{2(k-1)}.
	\]
	
	Let
	\[
	t_{k-1}(n-t)=\frac{k-2}{2(k-1)}(n-t)^2-\varepsilon,
	\qquad 0\le\varepsilon\le\frac{k-1}{8},
	\]
	we have
	\[
	e(G)=\frac{k-2}{2(k-1)}n^2+\frac{t}{k-1}n
	-\frac{t^2}{2(k-1)}-\frac t2+2-\varepsilon.
	\]
	Consequently,
	\begin{align*}
		e(G)-\Psi(t-1)
		&=\frac{2n-4k^3-4k^2t+2k^2+4kt+17k-2t-14}{2(k-1)}-\varepsilon\\
		&>0,
	\end{align*}
	where the last inequality follows from $0\le\varepsilon\leq (k-1)/8$ and 
	\(	n\geq 2k^6+2k^3t^2+2t^2\).
	
	Thus
	\(
	e(G)\leq \Psi(a)\leq \Psi(t-1)<e(G),
	\)
	a contradiction. This completes the proof of Claim 5.

	
	
	\medskip

	By Claim 5 and \(a+b=t+1\), it follows that either $ a=t+1 $ or $ a=t $. Let $ n'=|V(D)|=n-k(t+1) $.  We treat these two cases separately.
	
	\medskip
	\noindent\textbf{Case 1.}~$ a=t+1 $.
	\medskip
	
	In this case $b=0$ and $A=M$. By (\ref{eq:A-D}) and (\ref{eq:M-inside}), we have	
	\begin{align*}
		e(G[V(M)])+e_G(V(M),V(D))
		\leq&(k-1)(t+1)(n-k(t+1))+{k(t+1)\choose 2}-(k-1){t+1\choose 2}\\
	\end{align*} 

	i.e.,
	\begin{align}\label{Ceq:1}
		e_G(V(M))+e_G(V(M),V(D))\leq(k-1)(t+1)n+(\frac{k}{2}-\frac{k^2}{2}+\frac{1}{2})t^2+(k-k^2+\frac{1}{2})t+\frac{k}{2}-\frac{k^2}{2}	
	\end{align}
	
	Since $e(G)=c(n,t)$, it follows from \eqref{Ceq:1} that
	\begin{align*}
		e(D)= &e(G)-e_G(V(M),V(D))-e_G(V(M))\\
	\geq& c(n,t)-\left((k-1)(t+1)n+(\frac{k}{2}-\frac{k^2}{2}+\frac{1}{2})t^2+(k-k^2+\frac{1}{2})t+\frac{k}{2}-\frac{k^2}{2}\right)\\
		= &\frac{k-2}{2(k-1)}(n-k(t+1))^2-\frac{1}{k-1}(n-k(t+1))-t+3/2-\frac{1}{2(k-1)}-\epsilon\\
	\end{align*}

	i.e.,
	\begin{align}\label{Ceq:2}
		e(D)\geq \frac{k-2}{2(k-1)}n'^2-\frac{n'}{k-1}-t+\frac{3}{2}-\frac{1}{2(k-1)}-\epsilon.
	\end{align}

	Recall that $ D$ is $ K_k $-free. 
    Since \(0\le \varepsilon\le (k-1)/8\), we have
\(\frac32-\frac{1}{2(k-1)}-\varepsilon
\ge
1-\frac{k-1}{8}.\)
Moreover, \(n'=n-k(t+1)\ge 2k^6+2k^3t^2+2t^2-k(t+1)\).
Thus by Lemma \ref{mainlemma}, there exist \(k-1\) pairwise disjoint independent sets \(X_1,...,X_{k-1}\subseteq V(D)\) such that \[X_i\geq \frac{n'}{k-1}-\frac{(k-2)n'}{2(k-1)^3}-k-2k(k-1)\ \   (i\in[k-1]) \] and for every pair $ \{x,y\}\in {X_1\choose 2} $, the set  \(	G\left[N_D(x,y)\cap\left(\bigcup_{i=2}^{k-1}X_i\right)\right]\)  contains at least $ 2k(t+1) $ pairwise vertex-disjoint $ (k-2) $-cliques.
	
	We now consider the colors on the edges of $H[X_1]$.
	
	\medskip
	\textbf{Claim 6.}~For every $ \{x,y\}\in {X_1\choose 2} $, \(c(xy)\in c(E(M))\).
	\medskip
	
	Suppose, to the contrary, that there exist $ \{x,y\}\in {X_1\choose 2} $ and $ uv\in E(G)\backslash E(M) $ such that $ c(xy)=c(uv)$.  Let \(Q_1,\ldots,Q_{2k(t+1)}\) be pairwise vertex-disjoint $(k-2)$-cliques contained in
	\(N_D(x,y)\cap\left(\bigcup_{i=2}^{k-1}X_i\right).\)
	Since these cliques are pairwise vertex-disjoint, at most one of the edge sets
	\[
	E(Q_s)\cup E_G(\{x,y\},V(Q_s)), \quad
	 s\in[2k(t+1)],
	\]
	contains the edge $uv$. Hence we may choose $Q_s$ such that
\[	uv\notin E(Q_s)\cup E_G(\{x,y\},V(Q_s)).\]
All edges of the clique on $\{x,y\}\cup V(Q_s)$, except possibly $xy$, belong to $G$. Since $G$ is rainbow and $uv$ is the unique representative edge of the color $c(xy)$, the clique on $\{x,y\}\cup V(Q_s)$ is rainbow in $H$. Together with the cliques in $M$, it forms a rainbow copy of $(t+2)K_k$ in $H$, a contradiction.
	This completes the proof of Claim 6.
	
	\medskip
	Fix \(\{x,y\}\in {X_1\choose 2}\).	By Claim 6, there exist $ M_j\in 
	M $ and $uv\in E(M_j) $  such that $ c(xy)=c(uv) $. Since \(M_j\in A\), the vertex $ x_k^j\in M_j $ is friendly with at least $ k-1 $ pairwise vertex-disjoint \((k-1)\)-cliques in $ D $. At most two of these cliques meet \(\{x,y\}\), Since \(k\geq 4\), we may choose one of them \(R_1\) such that \(V(R_1)\cap \{x,y\}=\emptyset\). Moreover $ G\left[N_D(x,y)\cap  (\bigcup_{i=2}^{k-1}X_i)\right] $ contains at least $ 2k(t+1) $ vertex-disjoint $ (k-2) $-cliques. Since \(|V(R_1)|=k-1\), we may choose a \((k-2)\)-clique \(R_2\) such that \(V(R_1)\cap V(R_2)=\emptyset\). Therefore  \[V(M\backslash\{M_j\})\cup V(R_1)\cup V(R_2)\cup \{x_k^j,x,y\}\] contains a rainbow copy of \((t+2)K_k\) in \(H\), a contradiction. 
	This completes the proof of Case 1.	
	\medskip
	
	Next, we now consider the Case 2, where exactly one clique from $ M $ is contained in $B$.
	
	The remaining case is more delicate because one clique of \({M}\) has no highly friendly
	vertex. The next two claims show that this exceptional clique in \(B\) absorbs all colors appearing inside a large subset of \(X_1\).
	
	\medskip	
	\noindent\textbf{Case 2.}~ $ a=t, b=1 $
	\medskip
	
	Relabel the cliques in $M$ so that \(A=\{M_1,\ldots,M_t\}\) and \(B=\{M_{t+1}\}\). Let $ \gamma=I_{k-1}(D) $.
	
	By (\ref{eq:A-D}),  (\ref{eq:M-inside})and (\ref{eq:B-D}),  we have 	 
	\begin{align*}		&e(G[V(M)])+e_G(V(M),V(D))\\
		\leq&(k-1)a(n-k(t+1))+{k(t+1)\choose 2}-(k-1){a\choose 2}+kb(n-k(t+1)-\gamma+2)-3b\\
	\end{align*}
	i.e., 
	\begin{equation}\label{Ceq:22}
		e_G(V(M))+e_G(V(M),V(D))\leq((k-1)t+k)n+(-\frac{k^2}{2}+\frac{k+1}{2})t^2+(-k^2+k-\frac{1}{2})t-\frac{k^2}{2}+\frac{3k}{2}-k\gamma-3.
	\end{equation}
	It follows from (\ref{Ceq:22}) that
	\begin{align*}
		e(D)=&e(G)-e_G(V(M),V(D))-e_G(V(M))\\
        \geq & c(n,t)-\left(((k-1)t+k)n+(-\frac{k^2}{2}+\frac{k+1}{2})t^2+(-k^2+k-\frac{1}{2})t-\frac{k^2}{2}+\frac{3k}{2}-k\gamma-3\right) \\
		=&\frac{k-2}{2(k-1)}(n-k(t+1))^2-\frac{k}{k-1}(n-k(t+1))+k\gamma-kt-2k-\frac{1}{2}-\frac{1}{2(k-1)}+5-\epsilon,
	\end{align*}

	leading to
	\begin{equation}\label{eDlower}
		e(D)\geq \frac{k-2}{2(k-1)}n'^2-\frac{k}{k-1}n'+k\gamma-kt-2k+4-\epsilon.
	\end{equation}
	
	Since $ D $ is $K_k$-free, by applying Lemma \ref{gamma}, we obtain	
	\begin{align*}
		e(D)\leq& \gamma(n'-\gamma)+t_{k-2}(n'-\gamma)\\
		\leq&\gamma(n'-\gamma)+\frac{k-3}{2(k-2)}(n'-\gamma)^2\\ 
		=&-\frac{k-1}{2(k-2)}\gamma^2+\frac{n'}{k-2}\gamma+\frac{k-3}{2(k-2)}n'^2,
	\end{align*}
	i.e., 
	\begin{equation}\label{eDupper}
		e(D)\leq -\frac{k-1}{2(k-2)}\gamma^2+\frac{n'}{k-2}\gamma+\frac{k-3}{2(k-2)}n'^2.
	\end{equation}
	Define 
	\begin{align*}
		f(\gamma)
		=&\frac{k-1}{2(k-2)}\gamma^2-\frac{n'}{k-2}\gamma+k\gamma+\frac{n'^2}{2(k-1)(k-2)}-\frac{k}{k-1}n'-kt-2k+4-\epsilon.
	\end{align*} 
	Combining (\ref{eDlower}) and (\ref{eDupper}), we obtain $ f(\gamma)\leq 0$. 
	
	\medskip
	\textbf{Claim 7.}~$ \gamma\geq \frac{n'}{k-1}-(3k+2t+1). $
	\medskip
	
	Suppose to the contrary  that	\(\gamma<\gamma^*:=\frac{n'}{k-1}-(3k+2t+1)\).
	For every $x\le \gamma^*$,
	\[
	f'(x)=\frac{(k-1)x-n'+k(k-2)}{k-2}<0.
	\]
	Thus $f$ is decreasing on $(-\infty,\gamma^*]$, and hence \(	f(\gamma)>f(\gamma^*)\).
	
	Let $C:=3k+2t+1$. A direct calculation gives
	\[
	f(\gamma^*)
	=\frac{k-1}{2(k-2)}C^2-kC-kt-2k
	+\frac{9}{2}-\varepsilon.
	\]
	Using $0\le\varepsilon\le (k-1)/8$, we obtain
	\begin{align*}
		f(\gamma^*)
		&\ge \frac12 C^2-kC-kt-2k
		+\frac92-\frac{k-1}{8}\\
		&=\frac32 k^2+3kt+2t^2+2t+\frac92
		-\frac{k-1}{8}>0.
	\end{align*}
	Therefore $f(\gamma)>0$, contradicting $f(\gamma)\le0$. This completes the proof of Claim 7.

	\medskip
	
	By (\ref{eDlower}) and Claim 7, we have  
	\begin{equation}\label{Ceq:3}
		e(D)\geq \frac{k-2}{2(k-1)}n'^2-3k^2-3kt-3k+4-\epsilon.
	\end{equation}
	
	Recall that $ D$ is $ K_k $-free. By Lemma \ref{mainlemma}, there exist \(k-1\) disjoint independent sets \(X_1,...,X_{k-1}\subseteq V(D)\)  such that  \[|X_i|\geq \frac{n'}{k-1}-\frac{(k-2)n'}{2(k-1)^3}-k-2k(k-1) \ \ (i\in[k-1])\] and for every pair $ \{x,y\}\in {X_1\choose 2} $, $ G\left[N_D(x,y)\cap  (\bigcup_{i=2}^{k-1}X_i)\right] $ contains at least $ 2k(t+1) $ pairwise  vertex-disjoint $ (k-2) $-cliques. The lower bound on $n$ also implies \(|X_1|>k(t+1)+1\).
	
	We now consider the colors on the edges of $H[X_1]$.


	


	\medskip
	\textbf{Claim 8.}~For every \(\{x,y\}\in {X_1\choose 2}\), \(c(xy)\in c(E(M_{t+1}))\).
	\medskip
	
	Fix $\{x,y\}\in\binom{X_1}{2}$, and let $uv$ be the unique edge of $G$ with	\(c(uv)=c(xy)\).
	
	We first show that $uv\in E(M)$. Otherwise, let	\(Q_1,\ldots,Q_{2k(t+1)}\)	be pairwise vertex-disjoint $(k-2)$-cliques contained in \(N_D(x,y)\cap\left(\bigcup_{i=2}^{k-1}X_i\right)\).	
	As in Claim 6, we may choose one of them, say \(Q_s\), such that
\(
  uv\notin E(Q_s)\cup E_G(\{x,y\},V(Q_s)).
\) Then \(M\cup\bigl(\{x,y\}\vee Q_s\bigr)\) forms a rainbow copy of $(t+2)K_k$ in $H$, a contradiction. 
	
	Suppose that $uv\in E(M_j)$ for some $M_j\in A$. Since $x_k^j$ is friendly with at least $k-1$ pairwise vertex-disjoint $(k-1)$-cliques in $D$, and since $X_1$ is independent in $D$, at most two of these cliques meet $\{x,y\}$. As $k\ge4$, we may choose one of them, say $R_1$, such that \(	V(R_1)\cap\{x,y\}=\emptyset\).
	
	Among the $2k(t+1)$ pairwise vertex-disjoint $(k-2)$-cliques in \(	G\left[N_D(x,y)\cap\left(\bigcup_{i=2}^{k-1}X_i\right)\right]\),	we may choose one, say $R_2$, which is vertex-disjoint from $R_1$. Therefore, \[(M\setminus\{M_j\})
	\cup\bigl(\{x_k^j\}\vee R_1\bigr)
	\cup\bigl(\{x,y\}\vee R_2\bigr)\] forms a rainbow copy of $(t+2)K_k$ in $H$, a contradiction. Hence $uv\in E(M_{t+1})$, this completes the proof of Claim 8.

	\medskip
	\textbf{Claim 9.}~The set $ \{c(e)\ |\ e\in{X_1\choose 2}\} $ contains exactly one color.
	\medskip
	
	Suppose to the contrary that at least two colors occur on the edges of $H[X_1]$. Since \(|X_1|\geq 5\), there exist two vertex-disjoint edges	\(x_1y_1,\ x_2y_2\in\binom{X_1}{2}\) with \(	c(x_1y_1)\ne c(x_2y_2)\).
	For each $i\in\{1,2\}$, the set	\(N_D(x_i,y_i)\cap\left(\bigcup_{j=2}^{k-1}X_j\right)\) contains at least $2k(t+1)$ pairwise vertex-disjoint $(k-2)$-cliques. We may therefore choose two vertex-disjoint $(k-2)$-cliques $R_1,R_2$ such that
	\[
	V(R_i)\subseteq
	N_D(x_i,y_i)\cap\left(\bigcup_{j=2}^{k-1}X_j\right)
	\qquad (i\in\{1,2\}).
	\]
	By Claim~8, both colors $c(x_1y_1)$ and $c(x_2y_2)$ are represented by distinct edges of $M_{t+1}$. Thus
	\[
	(M\setminus\{M_{t+1}\})
	\cup\bigl(\{x_1,y_1\}\vee R_1\bigr)
	\cup\bigl(\{x_2,y_2\}\vee R_2\bigr)
	\]
	forms a rainbow copy of $(t+2)K_k$ in $H$, a contradiction. This completes the proof Claim 9.

	\medskip
	
	
	Let $\alpha$ be the unique color on the edges of $H[X_1]$, and let $e_\alpha$ be its unique representative edge in $G$. By Claim~8, \( e_\alpha\in E(M_{t+1})\). Define \(  G':=G-e_\alpha\).
	
	Since
	\[
	e(G')=c(n,t)-1
	=e(K_t\vee T_{n-t,k-1})+1
	>\ex(n,(t+1)K_k),
	\]
	where the equality for the extremal number follows from Theorem~1 and Lemma~2, the graph $G'$ contains $t+1$ pairwise vertex-disjoint copies of $K_k$, denoted by \(M'\).
	
	Since \(|X_1|> k(t+1)+1\) there exist two distinct vertices \( x,y\in X_1\setminus V(M')\).	  Moreover, \( G\left[N_D(x,y)\cap\left(\bigcup_{i=2}^{k-1}X_i\right)\right]\)  contains at least $2k(t+1)$ pairwise vertex-disjoint $(k-2)$-cliques. Since $|V(M')|=k(t+1)$, one of these cliques, say $R$, is vertex-disjoint from $V(M')$. Thus \( M'\cup\bigl(\{x,y\}\vee R\bigr)\) consists of $t+2$ pairwise vertex-disjoint copies of $K_k$.
	All edges in this family except $xy$ belong to $G'$, and hence have pairwise distinct colors. The edge $xy$ has color $\alpha$, whose unique representative edge $e_\alpha$ was deleted to obtain $G'$. Therefore \( M'\cup\bigl(\{x,y\}\vee R\bigr)\) is rainbow in $H$, a contradiction. This completes the proof of Theorem \ref{maintheorem}. \qed

\end{document}